\documentclass[11pt, reqno]{amsart}
\usepackage{pifont}
\usepackage{geometry}
\usepackage{titletoc}
\usepackage{stix2}

\usepackage{amsmath}
\usepackage{enumitem} 
\usepackage{mathtools} 
\usepackage[table]{xcolor} 
\usepackage[all]{xy} 
\usepackage{tikz} 
\usepackage{tikz-cd}
\usepackage{indentfirst} 
\usepackage[english]{babel} 
\usepackage{needspace}
\usepackage{setspace} 

\usepackage[colorlinks,linkcolor=red,anchorcolor=green,citecolor=blue]{hyperref} 
\hypersetup{linktocpage = true} 

\usepackage{rotating} 

\usepackage{ytableau} 
\usepackage{longtable} 
\newcolumntype{M}[1]{>{\centering\arraybackslash}m{#1}} 

\allowdisplaybreaks
\usepackage{fancyhdr}

\newcommand\cL{{\mathcal L}}

\theoremstyle{plain}
\newtheorem{thm}{Theorem}[section]
\newtheorem{lemma}[thm]{Lemma}
\newtheorem{prop}[thm]{Proposition}
\newtheorem{cor}[thm]{Corollary}
\newtheorem{defn}[thm]{Definition}

\theoremstyle{definition}
\newtheorem{example}[thm]{Example}
\newtheorem{remark}[thm]{Remark}
\newtheorem*{remark*}{Remark}

\newcommand{\btheorem}{\begin{thm}}
    \newcommand{\etheorem}{\end{thm}}
\newcommand{\bproposition}{\begin{prop}}
    \newcommand{\eproposition}{\end{prop}}
\newcommand{\bdefinition}{\begin{defn}}
    \newcommand{\edefinition}{\end{defn}}
\newcommand{\bcorollary}{\begin{cor}}
    \newcommand{\ecorollary}{\end{cor}}
\newcommand{\bproof}{\begin{proof}}
    \newcommand{\eproof}{\end{proof}}
\newcommand{\bremark}{\begin{remark}}
    \newcommand{\eremark}{\end{remark}}
\newcommand{\eexample}{\end{example}}
\newcommand{\bexample}{\begin{example}}

\newcommand{\elemma}{\end{lemma}}
\newcommand{\blemma}{\begin{lemma}}

\newcommand{\Div}{\operatorname{Div}}

\newcommand{\eps}{\varepsilon}

\renewcommand{\phi}{\varphi}

\newcommand{\beq}{\begin{equation}}
\newcommand{\eeq}{\end{equation}}
\newcommand{\ee}{\end{eqnarray*}}
\newcommand{\be}{\begin{eqnarray*}}

\newcommand{\bd}{\begin{enumerate}}
    \newcommand{\ed}{\end{enumerate}}

\newcommand{\Om}{\Omega}

\newcommand{\R}{{\mathbb R}}

\newcommand{\ov}[1]{\overline{#1}}

\newcommand{\Ric}{\mathrm{Ric}}

\newcommand{\lra}[1]{\left\langle #1\right\rangle}

\setlist[itemize]{leftmargin=*}
\setlist[enumerate]{leftmargin=*}

\numberwithin{equation}{section} 

\newcommand{\proofstep}[2]{%
  \par\Needspace{5\baselineskip}\addvspace{10pt}%
  \noindent\textbf{Step #1.}\enspace\textit{#2.}\par\nobreak
  \noindent\ignorespaces}

\renewcommand{\leftmark}{{\scriptsize Rigidity for semilinear equations with a subharmonic coefficient}}

\title{Rigidity for the critical Laplace equation \\with a subharmonic coefficient}


\author{Guodong Wei}

\address{Guodong Wei, School of Mathematics (Zhuhai), Sun Yat-Sen University,
Zhuhai, Guangdong, 519082, China}
\email{weigd3@mail.sysu.edu.cn}

\begin{document}
\begin{abstract}

We study the rigidity and classification of positive weak solutions
of the critical equation $-\Delta u=K u^{\frac{n+2}{n-2}}$ on a
complete noncompact Riemannian manifold $(M^n,g)$, $n\geq 3$,
with nonnegative Ricci curvature. Suppose that $K\in C^2(M)$ is
nonnegative and subharmonic, with $K\not\equiv 0$. We show that
the existence of a positive weak solution forces $K$ to be constant
and $(M^n,g)$ to be isometric to $\R^n$. This removes the
additional assumptions on the energy or decay of the solution
and on the behavior of $K$ at infinity in the rigidity theorems
of Catino and Monticelli. A key ingredient is a quadratic
lower bound for $w=u^{-\frac{2}{n-2}}$ in terms of the distance
from a point where $\Delta w$ is almost maximal. Applying this
bound on geodesic balls and on $M$, we obtain an interior estimate
for $\Delta w$ and the decay of $u$ at infinity, respectively.

\end{abstract} 

    \maketitle


    \medskip

    \section{Introduction}\label{intro}

In this article, we are concerned with the rigidity and
classification of positive solutions to the following semilinear
elliptic equation on a complete noncompact Riemannian manifold
$(M^n,g)$, $n\geq 3$,
\begin{equation}\label{Original Function}
    -\Delta u=K u^{\frac{n+2}{n-2}},
\end{equation}
where $\Delta=\Div\nabla$ denotes the Laplace--Beltrami operator
on $(M^n,g)$ and $K\in C^2(M)$ is the potential function.
In the Euclidean setting, \eqref{Original Function} arises in the problem of
prescribing the scalar curvature of a metric conformal to the
Euclidean metric. For the Yamabe problem and related questions,
see \cite{Sch,Yamabe} and \cite{GL,HXZ,Mar,XZ}. Semilinear
elliptic equations also arise in the study of nonlinear scalar
fields \cite{Berestycki} and stationary solutions of the Euler
equation on $\mathbb S^2$ \cite{S2Constantin2,ConstantinGermain}.

When $M=\R^n$ and $K\equiv 1$, equation \eqref{Original Function}
reduces to the classical critical Lane--Emden equation
\begin{equation}\label{Lane}
    -\Delta u=u^{\frac{n+2}{n-2}}.
\end{equation}
Gidas, Ni, and Nirenberg \cite{classification2} proved the radial
symmetry of positive solutions of \eqref{Lane} under a suitable
decay assumption at infinity. Using the method of moving planes,
Caffarelli, Gidas, and Spruck \cite{GidasRemove} removed this
assumption and showed that every positive solution on $\R^n$ is
given by
\begin{equation}\label{explicit solution}
    u(x)=\left(\frac{1}{a+b|x-x_0|^2}\right)^{\frac{n-2}{2}},
\end{equation}
where $x_0\in\R^n$ and $a,b>0$ satisfy $n(n-2)ab=1$.

Li and Zhu \cite{LiZhu} introduced the method of moving spheres
in their study of the corresponding problem on the upper half-space
$\R^n_+$ with a nonlinear Neumann boundary condition. We refer the
reader to Li and Zhang \cite{Li} for more general Liouville-type
theorems and to Ciraolo, Cozzi, and Gatti \cite{CCG} for
quantitative symmetry results.

For the weighted critical equation associated with the
Caffarelli--Kohn--Nirenberg inequalities, Catino, Monticelli, and
Roncoroni \cite{CMRweighted} obtained a classification in the
symmetry region. When the intrinsic dimension lies strictly
between two and four, their result requires no finite-energy
assumption.

For a variable potential $K$, the solvability of
\eqref{Original Function} on $\R^n$ depends on the sign of $K$
and its behavior at infinity. Ni \cite{Ni} obtained infinitely
many bounded positive solutions under suitable decay assumptions
on $|K|$. He also proved nonexistence if $K<0$ on $\R^n$ and,
for some $C>0$ and $\sigma<2$,
\[
    |K(x)|\geq C|x|^{-\sigma}\quad\text{for all sufficiently large }|x|.
\]
Lin \cite{Lin} treated the borderline case
$K(x)\leq -C(1+|x|)^{-2}$ on $\R^n$. For nonnegative $K$,
Ni \cite{Ni} showed that no positive solution exists if
$K(x)\geq C|x|^2$ for all sufficiently large $|x|$.
For related existence results, see Ding and Ni \cite{DingNi,DingWeiYue}.

On a complete noncompact Riemannian manifold with nonnegative
Ricci curvature, a natural question is whether the existence of
a positive solution of \eqref{Lane} already implies that $(M^n,g)$
is isometric to $\R^n$.

A similar question arises in CR geometry. Catino, Li, Monticelli,
and Roncoroni \cite{CLMR} proved that every positive solution of
the CR Yamabe equation on the Heisenberg group $\mathbb H^1$ is a
Jerison--Lee bubble. Catino, Monticelli, Roncoroni, and Wang
\cite{CMRW} further showed that, among complete three-dimensional
Sasakian manifolds with nonnegative Tanaka--Webster scalar curvature,
the existence of such a solution characterizes $\mathbb H^1$ up to
CR isometry.

For the subcritical Lane--Emden equation on Riemannian manifolds,
see He, Sun, and Wang \cite{HSW}. We refer the reader to
\cite{Bidaut,BidautMF,Castorina,GidasGlobal,SunYuhua,HHW} for
related Liouville-type results.

In their pioneering work, Catino and Monticelli \cite{Catino}
studied the critical equation \eqref{Original Function} with a
nonnegative subharmonic potential $K$. They gave conditions
under which the existence of a positive solution forces the
potential to be constant and the manifold to be isometric to
Euclidean space. We recall two of their results.

Throughout this paper, manifolds are understood to be connected
and without boundary. We denote by $r(x)$ the distance from $x$
to a fixed point $o\in M$. A nonnegative solution $u$ of
\eqref{Original Function} is said to have finite energy if
\begin{equation}\label{finite energy}
    K u^{\frac{2n}{n-2}}\in L^1(M),
    \qquad |\nabla u|\in L^2(M).
\end{equation}

For finite-energy solutions, Catino and Monticelli proved the
following theorem.

\btheorem[Theorem 1.8 in \textup{\cite{Catino}}]\label{Catino finite}
Let $(M^n,g)$, $n\geq 3$, be a complete noncompact Riemannian manifold
with nonnegative Ricci curvature. Let $u\in C^2(M)$ be a nonnegative
finite-energy solution of \eqref{Original Function}, where
$K\in C^2(M)$ satisfies $K\geq 0$, $K\not\equiv 0$, and $\Delta K\geq 0$.
Assume that, outside a compact subset of $M$,
\begin{equation*}
    \textup{(i)}\quad K(x)\leq C\bigl(1+r(x)^2\bigr),
    \qquad\text{or}\qquad
    \textup{(ii)}\quad |\nabla K(x)|\leq \frac{C}{r(x)}K(x).
\end{equation*}
Then either $u\equiv 0$ on $M$, or $(M^n,g)$ is isometric to
$\R^n$ and $u$ is given by
\eqref{explicit solution}, with $K\equiv n(n-2)ab$.
\etheorem

In dimension three, condition \textup{(ii)} in
Theorem~\ref{Catino finite} suffices even without the finite-energy
assumption. In higher dimensions, Catino and Monticelli
\cite{Catino} obtained the same conclusion under additional
pointwise bounds on $u$ and $K$ at infinity.

\btheorem[Theorem 1.9 in \textup{\cite{Catino}}]\label{Catino decay}
Let $(M^n,g)$, $n\geq 3$, be a complete noncompact Riemannian manifold
with nonnegative Ricci curvature. Let $u\in C^2(M)$ be a nonnegative
solution of \eqref{Original Function}, where $K\in C^2(M)$ satisfies
$K\geq 0$, $K\not\equiv 0$, and $\Delta K\geq 0$. Assume that
\[
    |\nabla K(x)|\leq \frac{C}{r(x)}K(x)
\]
outside a compact subset of $M$. If $n\geq 4$, assume further that
\[
    u(x)\leq C r(x)^\alpha
    \quad\text{and}\quad
    K(x)\geq \frac{c}{r(x)^\sigma}
\]
outside a compact subset of $M$, where
\[
    \alpha <
    \max\left\{
    -\frac{(n-2)(n-4)}{2(n-3)},
    -\frac{(n-2)^2\sigma+2(n-2)(n-6)}{4(n-4)}
    \right\}.
\]
Then either $u\equiv 0$ on $M$, or $(M^n,g)$ is isometric to
$\R^n$ and $u$ is given by
\eqref{explicit solution} with $K\equiv n(n-2)ab$.
\etheorem

The geometric conclusion in both theorems is closely related to
the work of Tashiro \cite{Tashiro} and of Catino, Mantegazza, and
Mazzieri \cite{CatinoGlobal}. More precisely, if a nonconstant
function $f$ satisfies
\[
    \nabla^2 f=\frac{\Delta f}{n}\,g,\qquad
    \Ric(\nabla f,\nabla f)=0,
\]
then, under the above geometric assumptions, either $M$ splits
isometrically as a product $\R\times\Sigma$ and $f$ is affine in
the $\R$-variable, or $M$ is isometric to $\R^n$ and $f$ is a
quadratic polynomial. We refer to \cite[Lemma~2.10]{Catino} for
the precise statement.

When $K\equiv 1$, Theorem~\ref{Catino decay} gives Euclidean
rigidity in dimension three. Using the $P$-function method,
Ciraolo, Farina, and Polvara \cite{Ciraolo} extended this result
to dimensions four and five and obtained the following decay
criterion in higher dimensions.

\btheorem[Theorem 1.1 in \textup{\cite{Ciraolo}}]\label{thm:CFP}
Let $(M^n,g)$, $n\geq 3$, be a complete noncompact Riemannian
manifold with nonnegative Ricci curvature, and let $u\in C^3(M)$
be a positive solution of \eqref{Lane}. Assume that at least one
of the following conditions holds.
\begin{enumerate}
    \item[\textup{(i)}] $3\leq n\leq 5$.
    \item[\textup{(ii)}] $n\geq 6$ and $u(x)=O(r(x)^{-\alpha})$
    for some $\alpha>\dfrac{(n-6)(n-2)}{4(n-4)}$.
    \item[\textup{(iii)}] $n\geq 3$ and $u\in L^{\frac{2n}{n-2}}(M)$.
\end{enumerate}
Then $(M^n,g)$ is isometric to $\R^n$ and $u$ is given by \eqref{explicit solution} with $n(n-2)ab=1$.
\etheorem

Sun and Wang \cite{Sunlinlin} also applied the $P$-function
method to the critical $p$-Laplace equation
\[
    -\Delta_p u=u^{\frac{np}{n-p}-1},\qquad 1<p<n.
\]
For earlier classification results in $\R^n$, see Catino,
Monticelli, and Roncoroni \cite{CMR} and Ou \cite{Ou}.
Recently, He, Sun, and Wang \cite[Theorem~1.1]{HSWcritical}
proved that for every $1<p<n$, the existence of a positive weak
solution on a complete noncompact Riemannian manifold with
nonnegative Ricci curvature implies that the manifold is
isometric to $\R^n$ and the solution is an Aubin--Talenti bubble.

A related rigidity problem for the $n$-Laplacian concerns the
Liouville equation $-\Delta_n v=e^v$. When $n=2$, Chen and Li
\cite{Chen} classified the solutions on $\R^2$ satisfying
$\int_{\R^2}e^v\,dx<\infty$. On complete noncompact manifolds with
nonnegative Ricci curvature, Catino, Monticelli, and Roncoroni
\cite{CMRliouville} established Euclidean rigidity and classified
the solutions under a sharp logarithmic lower bound on $v$.
For the Gagliardo--Nirenberg quotients with $1<p<n/(n-2)$, the
same authors \cite{CMRgn} showed that the existence of a positive
critical point forces the manifold to be isometric to $\R^n$.
Moreover, every such critical point is an extremal.

Returning to \eqref{Original Function} with a variable potential
$K$, Si and the present author \cite{SiWei} extended
Theorem~\ref{Catino decay} to the case $|\nabla K|\leq C r^{-\beta}K$
under suitable dimension-dependent assumptions on $\beta>0$,
$u$, and $K$. We also obtained rigidity
results under the quasi-log-subharmonicity condition
$K\Delta K\geq c|\nabla K|^2$ for some $c>0$.
In dimension four, we showed that no asymptotic assumption on $u$
is needed if $K$ satisfies this condition on $M$ and
$K(x)\geq C r(x)^{-\sigma}$ outside a compact set for some
$\sigma<2$.

Let $K$ be nonnegative and subharmonic on a complete noncompact
manifold with nonnegative Ricci curvature. Does the existence of
a positive solution of \eqref{Original Function} force $K$ to be constant?
We give an affirmative answer. For $K\not\equiv 0$,
the conclusions of Theorems~\ref{Catino finite} and~\ref{Catino decay}
hold in every dimension $n\geq 3$ without any assumption on
the energy of $u$ or on the behavior of $u$ and $K$ at infinity.

\btheorem\label{thm:main}
Let $(M^n,g)$, $n\geq 3$, be a complete, connected, noncompact
Riemannian manifold without boundary and with nonnegative Ricci
curvature. Suppose that $K\in C^2(M)$ satisfies
\[
    K\geq 0,\qquad K\not\equiv 0,\qquad \Delta K\geq 0
    \quad\text{on } M.
\]
If \eqref{Original Function} admits a positive weak solution
$u\in W_{\mathrm{loc}}^{1,2}(M)$, then $K\equiv K_0$ for some
constant $K_0>0$ and $(M^n,g)$ is isometric to Euclidean
space $\R^n$. Moreover, under this isometry,
\[
    u(x)=\frac{1}{\bigl(a+b|x-x_0|^2\bigr)^{\frac{n-2}{2}}},
    \qquad x\in\R^n,
\]
where $x_0\in\R^n$ is the unique maximum point of $u$ and
$a,b>0$ satisfy $n(n-2)ab=K_0$. 
\etheorem

\begin{remark*}
In Theorem~\ref{thm:main}, strict positivity of $K$ is a conclusion.
The assumption $K\geq0$ cannot be dropped. For example, let
\[
    u(x)=1+|x|^2,\qquad
    K(x)=-\frac{12}{(1+|x|^2)^2},\qquad x\in\R^6.
\]
The critical exponent in dimension six is $2$. A direct computation gives
\[
    -\Delta u=Ku^2,\quad \Delta K>0.
\]
Thus $u$ is a positive solution of \eqref{Original Function},
whereas $K$ is strictly subharmonic and nonconstant.
\end{remark*}

Hereafter $(M^n,g)$ satisfies the geometric assumptions of
Theorem~\ref{thm:main}. Let $B_s(z)$ denote the geodesic ball
of radius $s$ centered at $z$. We use the positive representative
given by Lemma~\ref{lem:regular}. For a positive weak solution of
\eqref{Original Function}, set
\[
    w=u^{-\frac{2}{n-2}},\qquad P=\Delta w.
\]
We refer to $P$ as the pressure. If $K\geq0$ and the solution is defined on all of $M$, then
$u$ is superharmonic. It follows from \eqref{eq:upper} that
$w$ grows at most quadratically. In the proof of
Theorem~\ref{thm:main}, we use the following interior estimate
to deduce a uniform bound for $P$ from this growth bound for $w$.

\btheorem\label{thm:local}
Let $u$ be a positive weak solution of \eqref{Original Function}
in $B_{2D}(z)$, where $D>0$ and $K\in C^2(B_{2D}(z))$ is
nonnegative and subharmonic. Then
\begin{equation}\label{eq:local}
    D^2\sup_{B_D(z)}P\leq C_n\sup_{B_{2D}(z)}w,
\end{equation}
where $C_n$ is a positive constant depending only on $n$.
\etheorem

In terms of $w$, equation \eqref{Original Function} reads
\[
    wP=\frac{n}{2}|\nabla w|^2+\frac{2}{n-2}K.
\]
Consequently, Theorem~\ref{thm:local} also gives
\begin{equation}\label{eq:localf}
    D^2\sup_{B_D(z)}
    \left(\frac{2}{n-2}K+\frac{n}{2}|\nabla w|^2\right)
    \leq C_n\left(\sup_{B_{2D}(z)}w\right)^2.
\end{equation}
The constant in \eqref{eq:local} is independent of $K$ and of
the volume of $B_{2D}(z)$. In particular, we do not need a
positive lower bound for $K$ on the ball.

For a variable potential $K$, the main idea is to use the
superharmonicity of $u(H-P)$, where $H$ is a constant upper bound
for $P$ on the ball under consideration. This allows us to adapt
the first contact argument of He, Sun, and Wang \cite[Proposition~5.2]{HSWcritical} to prove the quadratic
lower bound for $w$ in Lemma~\ref{lem:prop}. From this lemma
we deduce both the interior pressure estimate \eqref{eq:local}
and the decay $u=O(r^{2-n})$ at infinity.

\medskip
\noindent\emph{Outline of the proof.}
To prove Theorem~\ref{thm:main}, it suffices to show that $P$ is
constant. In this case $P>0$ by \eqref{eq:wp}, since $K$ is
positive somewhere. Proposition~\ref{prop:pressure} then gives
\[
    \nabla^2w=\frac{P}{n}g,\qquad \Ric(\nabla w,\nabla w)=0.
\]
Thus $\Delta w=P>0$ rules out the splitting case in
\cite[Lemma~2.10]{Catino}, and $(M^n,g)$ is isometric to $\R^n$.
Differentiating \eqref{eq:wp} then gives $\nabla K=0$.

By \eqref{eq:drift}, $\Div(u^2\nabla P)\geq 0$. Testing this
inequality against $\eta^2P$ with a standard cut-off function,
we obtain
\[
    \int_{B_R(o)}u^2|\nabla P|^2\,d\mu
    \leq \frac{C}{R^2}
    \int_{B_{2R}(o)\setminus B_R(o)}u^2P^2\,d\mu.
\]
By Bishop--Gromov volume comparison, the right-hand side is
$O(R^{2-n})$ provided $P$ is bounded and $u=O(r^{2-n})$ at infinity.
The boundedness of $P$ follows from \eqref{eq:local} and
\eqref{eq:upper}. The decay of $u$ is equivalent to a quadratic
lower bound for $w$ at infinity.

By Lemma~\ref{lem:prop}, if $P(x)>0$ and
$\sup_{B_T(x)}P\leq(1+\eps)P(x)$, then
\[
    w(y)\geq\frac{P(x)}{8n}\,d(x,y)^2
    \quad\text{for}\quad
    N\sqrt{\frac{w(x)}{P(x)}}\leq d(x,y)<\frac{T}{4},
\]
where $N\geq\sqrt{8n}$ depends only on $n$ and $\eps=N^{-2n}$.

For \eqref{eq:local}, we maximize
\[
    \left(\frac{3D}{2}-d(z,\cdot)\right)^2P
    \quad\text{on }\ov{B}_{\frac{3D}{2}}(z).
\]
If the maximum is positive and attained at $x$, the hypothesis
of the lemma holds when $T$ is a sufficiently small fixed
multiple of $3D/2-d(z,x)$.
Either we can apply the lemma at distance $T/8$, or
$T/8<N\sqrt{w(x)/P(x)}$. In both cases
$T^2P(x)\leq C_n\sup_{B_{2D}(z)}w$, which gives \eqref{eq:local}
by the choice of $x$.

On $M$, we now have $0<\sup_M P<\infty$. We choose $x$ with
$(1+\eps)P(x)>\sup_M P$ and apply the lemma again with $T=\infty$. This gives the desired
lower bound for $w$ at infinity. Letting $R\to\infty$ in the
integral estimate above, we conclude that $\nabla P\equiv 0$.

In the proof of Lemma~\ref{lem:prop}, we normalize $P(x)=1$
and put $H=1+\eps$. If the lower bound fails, let $R$ be
the first radius in the stated range for which $w(p)\leq R^2/(8n)$
at some $p\in\partial B_R(x)$. From the gradient bound for $\sqrt w$
we construct a quadratic upper bound for $w$ on $B_{4R}(x)$.
For some $\delta,c_n>0$ depending only on $n$, the difference
$D_R$ between this bound and $w$ satisfies
\[
    \Delta D_R\leq H-P\quad\text{in }B_{4R}(x),\qquad
    D_R\geq c_n R^2\quad\text{in }B_{\delta R}(p).
\]
Since $(5R)^{n-2}u\geq 1$ on $B_{4R}(x)$, we can control $H-P$
by the superharmonic function $(5R)^{n-2}u(H-P)$. Thus
\[
    U=\frac{D_R}{R^2}+(5R)^{n-2}u(H-P)
\]
satisfies \(\Delta U\leq\frac{U}{R^2}\). Comparison on an annulus centered at $p$ gives a uniform positive
lower bound for $U$ on $\ov{B}_{R/N}(x)$. There $D_R/R^2$ is
small for large $N$, and $H-P\leq N^{-2n}$ wherever $P\geq 1$.
It follows that
\[
    z\in\ov{B}_{\frac{R}{N}}(x),\quad P(z)\geq 1
    \quad\Longrightarrow\quad
    \sqrt{w(z)}<\frac{R}{N^2}.
\]
At $x$ this gives $N\sqrt{w(x)}<R/N$. By the minimality of $R$,
the quadratic lower bound thus holds on $\partial B_{R/N}(x)$.
The maximum principle gives a point $z$ on this sphere with
$P(z)\geq P(x)=1$. Applying the same estimate at $z$, we obtain
\[
    \frac{R}{N\sqrt{8n}}<\sqrt{w(z)}<\frac{R}{N^2},
\]
a contradiction since $N\geq\sqrt{8n}$.

\medskip
\noindent\emph{Organization.}
In Section~\ref{sec:prelim}, we derive the identity for the
pressure. Section~\ref{sec:local} is devoted to the proofs of
Lemma~\ref{lem:prop} and Theorem~\ref{thm:local}. Finally, we
prove Theorem~\ref{thm:main} and Corollary~\ref{cor:energy} in
Section~\ref{sec:rigid}.

\medskip

\section{Preliminaries}\label{sec:prelim}

\medskip

\subsection{Weak solutions and local regularity}\label{sub:weak}
Let $\Om$ be a connected open subset of $M$, and let $d\mu$
denote the Riemannian volume element. A nonnegative function
$u\in W_{\mathrm{loc}}^{1,2}(\Om)$ is a weak solution of
\eqref{Original Function} in $\Om$ if
\begin{equation}\label{eq:weak}
  \int_\Om\lra{\nabla u,\nabla\varphi}\,d\mu
   =\int_\Om K u^{\frac{n+2}{n-2}}\varphi\,d\mu
\end{equation}
for all $\varphi\in C_c^\infty(\Om)$. We say that the solution
is positive if $u>0$ almost everywhere in $\Om$.

To derive the identity for the pressure, we shall differentiate
the equation for $w$ twice. We first prove the following
regularity result.

\begin{lemma}\label{lem:regular}
If $K\in C^2(\Om)$ is nonnegative, every positive weak solution of
\eqref{Original Function} has a strictly positive representative in
$C_{\mathrm{loc}}^{3,\alpha}(\Om)$ for every $0<\alpha<1$.
\end{lemma}

\begin{proof}
We follow the argument of Brezis and Kato \cite{BK}. Let
$B\Subset\Om$ be a coordinate ball and set $V=K u^{4/(n-2)}$,
so that $-\Delta u=Vu$ in $B$. By the Sobolev embedding theorem,
$u\in L^{2n/(n-2)}(B)$. Since $K$ is bounded on $B$, we have
\[
    V^{\frac{n}{2}}=K^{\frac{n}{2}}u^{\frac{2n}{n-2}}\in L^1(B).
\]
Thus $V\in L^{n/2}(B)$ and, by H\"older's inequality,
$Vu\in L^{2n/(n+2)}(B)$. It follows by density that we may take
any $\varphi\in W^{1,2}_0(B)$ as a test function in \eqref{eq:weak}.

We claim that for any $s\geq 1$ and any concentric ball
$B'\Subset B$,
\[
    u\in L^{2s}(B)
    \quad\Longrightarrow\quad
    u\in L^{\frac{2sn}{n-2}}(B').
\]
To this end, choose a nonnegative cut-off function
$\eta\in C_c^\infty(B)$ such that $\eta=1$ on $B'$.

For $j>0$, let $u_j=\min\{u,j\}$ and set
\[
                  F_j=u u_j^{s-1},\qquad G_j=u u_j^{2s-2}.
\]
For each fixed $j$, $F_j$ and $G_j$ are Lipschitz functions of
$u$ vanishing at zero. Thus $\eta^2G_j\in W^{1,2}_0(B)$. Note
that $uG_j=F_j^2$. To estimate the gradient term, set
$A_j=\lra{\nabla u,\nabla G_j}$. On $\{u<j\}$, we have
\begin{align*}
          A_j&=(2s-1)u^{2s-2}|\nabla u|^2,\\
          |\nabla F_j|^2&=s^2 u^{2s-2}|\nabla u|^2 .
\end{align*}
On $\{u>j\}$, both quantities are equal to $j^{2s-2}|\nabla u|^2$.
Since $\nabla u=0$ almost everywhere on $\{u=j\}$, it follows
from the Sobolev chain rule that
\[
           |\nabla F_j|^2\le s^2 A_j,\qquad
           G_j|\nabla u|\le F_j A_j^{\frac{1}{2}}
\]
almost everywhere. Taking $\varphi=\eta^2G_j$ in \eqref{eq:weak}
and using $uG_j=F_j^2$, we obtain
\[
 \int_B\eta^2 A_j\,d\mu
    =\int_B V(\eta F_j)^2\,d\mu
       -2\int_B\eta G_j\lra{\nabla u,\nabla\eta}\,d\mu .
\]
By Young's inequality,
\[
    2\eta G_j|\nabla u||\nabla\eta|
       \leq 2\eta A_j^{\frac{1}{2}}F_j|\nabla\eta|
       \leq \frac{1}{2}\eta^2 A_j+2F_j^2|\nabla\eta|^2.
\]
Using this estimate in the preceding identity and observing that
\[
    |\nabla(\eta F_j)|^2
       \leq 2s^2\eta^2 A_j+2F_j^2|\nabla\eta|^2,
\]
we obtain
\begin{equation*}
 \int_B|\nabla(\eta F_j)|^2\,d\mu
    \le 4s^2\int_B V(\eta F_j)^2\,d\mu
      +(8s^2+2)\int_B F_j^2|\nabla\eta|^2\,d\mu .
\end{equation*}

The Sobolev inequality on $B$ applied to $\eta F_j$ gives
\begin{equation}\label{eq:iteration}
   \|\eta F_j\|_{L^{\frac{2n}{n-2}}(B)}^2
      \le C_{s,B}\left(
            \int_B V(\eta F_j)^2\,d\mu
            +\int_B F_j^2|\nabla\eta|^2\,d\mu\right).
\end{equation}
Here the constant is independent of $j$. We estimate the first
integral on the right separately on two sets. On $\{V\le \Lambda\}$
it is bounded by $\Lambda\|\eta F_j\|_{L^2(B)}^2$. On
$\{V>\Lambda\}$, H\"older's inequality with conjugate exponents
$n/2$ and $n/(n-2)$ gives
\[
   \int_{B\cap\{V>\Lambda\}} V(\eta F_j)^2\,d\mu
      \le\|V\mathbf1_{\{V>\Lambda\}}\|_{L^{\frac{n}{2}}(B)}
                    \|\eta F_j\|_{L^{\frac{2n}{n-2}}(B)}^2 .
\]
Since $V\in L^{n/2}(B)$, we can choose $\Lambda$ sufficiently
large, independently of $j$, such that
\[
    C_{s,B}\|V\mathbf1_{\{V>\Lambda\}}\|_{L^{\frac{n}{2}}(B)}
       \leq \frac{1}{2}.
\]
Substituting the two estimates into \eqref{eq:iteration}, we
absorb the contribution from $\{V>\Lambda\}$ into the left-hand
side. Since $F_j\leq u^s$, we obtain
\[
   \|\eta F_j\|_{L^{\frac{2n}{n-2}}(B)}^2
   \leq C_{s,B,\eta,\Lambda}\int_B u^{2s}\,d\mu.
\]
Letting $j\to\infty$ and using the monotone convergence theorem,
we obtain $u^s\in L^{2n/(n-2)}(B')$, as claimed.

Starting with $s=1$, we iterate this estimate on concentric balls
decreasing to a fixed ball $B'\Subset B$. Each iteration multiplies
the integrability exponent by $n/(n-2)>1$. Thus for any
$1\leq p<\infty$, after finitely many steps we have $u\in L^p(B')$.
Since $B$ and $B'$ are arbitrary, $u\in L^p_{\mathrm{loc}}(\Om)$.
In particular,
\[
    K u^{\frac{n+2}{n-2}}\in L^p_{\mathrm{loc}}(\Om)
    \qquad\text{for all }1\leq p<\infty.
\]
By the interior $L^p$ estimates \cite{GT}, we have
$u\in W^{2,p}_{\mathrm{loc}}(\Om)$ for $1<p<\infty$.
Taking $p>n/(1-\alpha)$ and applying the Sobolev embedding
theorem, we obtain $u\in C^{1,\alpha}_{\mathrm{loc}}(\Om)$.
This continuous representative is nonnegative everywhere
since it is nonnegative almost everywhere.

Since $t\mapsto t^{(n+2)/(n-2)}$ is locally Lipschitz on
$[0,\infty)$, the interior Schauder estimates give
$u\in C^{2,\alpha}_{\mathrm{loc}}(\Om)$. Also, $-\Delta u\geq 0$
since $K\geq 0$. By the strong minimum principle, either $u\equiv 0$
or $u>0$ in $\Om$. The first case is excluded since $u$ is
positive almost everywhere. Thus $u$ is bounded away from zero
on each compact subset of $\Om$. It follows that
$Ku^{(n+2)/(n-2)}\in C^{1,\alpha}_{\mathrm{loc}}(\Om)$.
A second application of the Schauder estimates completes the proof.
\end{proof}
\medskip

\subsection{Distance comparison}
\label{sub:comparison}
In the proof of Lemma~\ref{lem:prop}, we shall use the squared
distance from a point $x$ and a negative power of the distance
from another point $p$. Since the comparison domains may meet
the cut loci of both points, we recall the following inequalities
in the sense of distributions.

\begin{lemma}\label{lem:distance}
Fix $p\in M$ and write $\rho=d(p,\cdot)$. In the sense of
distributions, $\Delta\rho^2\le2n$ on $M$. Moreover, for every $m>0$,
\begin{equation}\label{eq:power}
        \Delta\rho^{-m}\ge m(m+2-n)\rho^{-m-2}
                \quad\text{on }M\setminus\{p\}.
\end{equation}
\end{lemma}

\begin{proof}
Let $\phi\ge0$ be a smooth test function supported in a compact
subset of $M\setminus\{p\}$. In polar coordinates at $p$ let
$c(\xi)$ be the cut time in the unit direction $\xi$, and let
$J(t,\xi)$ be the volume density for $0<t<c(\xi)$. The usual
Laplacian comparison~\cite{Pet} gives
$\partial_t\log J\le(n-1)/t$ on this interval.

Along each minimizing geodesic $t\mapsto\exp_p(t\xi)$,
the function $\phi$ vanishes near $t=0$. Integrating by parts
in $t$, we obtain
\[
 -\int_0^{c(\xi)}\partial_t\phi\,J\,dt
    =-\lim_{t\uparrow c(\xi)}(\phi J)(t,\xi)
        +\int_0^{c(\xi)}\phi\,\partial_t J\,dt .
\]
The boundary term is nonpositive. Indeed, if $c(\xi)<\infty$,
the Jacobian of the exponential map has a nonnegative limit
as $t\uparrow c(\xi)$. If $c(\xi)=\infty$, the boundary term
vanishes since $\phi$ has compact support. We now use the upper
bound for $\partial_t\log J$ and integrate with respect to $\xi$.
Since the cut locus has measure zero, we obtain
\begin{equation}\label{eq:distweak}
  -\int_M\lra{\nabla\rho,\nabla\phi}\,d\mu
                 \le\int_M\frac{n-1}{\rho}\phi\,d\mu .
\end{equation}

By approximation, the same inequality holds for nonnegative
Lipschitz functions with compact support away from $p$. Indeed,
one can use a partition of unity and mollify in each coordinate
chart with a nonnegative kernel. Taking $2\rho\phi$ as a test
function in \eqref{eq:distweak} and using $|\nabla\rho|=1$ almost
everywhere, we obtain $\Delta\rho^2\le2(n-1)+2$ away from $p$.
Since the squared distance is smooth in a normal neighborhood
of $p$, the inequality extends to $p$ by continuity.

For $h(t)=t^{-m}$, we have $h'<0$. Hence $-h'(\rho)\phi$ is an
admissible nonnegative test function in \eqref{eq:distweak}.
Expanding its gradient and using $|\nabla\rho|=1$ almost
everywhere, we obtain
\[
 -\int_M\lra{\nabla h(\rho),\nabla\phi}\,d\mu
     \ge\int_M\left(h''(\rho)+\frac{n-1}{\rho}h'(\rho)\right)\phi\,d\mu .
\]
Substituting $h'(t)=-mt^{-m-1}$ and $h''(t)=m(m+1)t^{-m-2}$
gives \eqref{eq:power}.
\end{proof}

We shall also use the weak comparison principle on annuli whose
boundaries need not be smooth. More generally, let $G\Subset M$
be open and let $b,v\in C(\overline G)\cap W^{1,2}_{\mathrm{loc}}(G)$.
Suppose that $b\le v$ on $\partial G$ and that, for some $\tau\ge0$,
\[
                (\Delta-\tau)b\ge0\ge(\Delta-\tau)v
                     \quad\text{in }G
\]
in distributions. Then $b\le v$ in $G$.

Indeed, for any $\delta>0$, the set $\{b-v\ge\delta\}$ in
$\overline G$ is compact and disjoint from $\partial G$. Hence
$\psi=(b-v-\delta)_+$ has compact support in $G$. As above, we
approximate $\psi$ in $W^{1,2}$ by nonnegative smooth functions
supported in a common compact subset of $G$. Taking these functions
as test functions in the inequality for $b-v$ and passing to the
limit, we obtain
\[
        \int_G|\nabla\psi|^2\,d\mu
          +\tau\int_G(\psi+\delta)\psi\,d\mu\le0 .
\]
Both terms are nonnegative. Extending $\psi$ by zero outside $G$
gives a compactly supported function on $M$ with vanishing weak
gradient. It is constant by connectedness and hence zero by
noncompactness. Letting $\delta\downarrow0$ proves comparison.

Finally, let $u$ be a positive weak solution of
\eqref{Original Function} on $M$ with $K\geq 0$. Fix $o\in M$
and set $r=d(o,\cdot)$. By Lemma~\ref{lem:regular}, $u$ is
positive and superharmonic. It follows from Catino and Monticelli
\cite[Lemma~2.8]{Catino} that $u\geq c r^{2-n}$ outside a
sufficiently large ball. Since $u$ has a positive minimum on
the closed ball, we obtain
\begin{equation}\label{eq:upper}
      u\ge c(1+r)^{2-n}
           \quad\text{and hence}\quad w\le C(1+r)^2
                       \quad\text{on }M .
\end{equation}
To bound the pressure in Theorem~\ref{thm:main}, we shall use
\eqref{eq:upper} together with the interior estimate in
Section~\ref{sec:local}.

\Needspace{9\baselineskip}
\medskip

\subsection{An identity for the pressure}
\label{sub:pressure}
Let $u$ be a positive weak solution of \eqref{Original Function}
in $\Om$, where $K\in C^2(\Om)$ is nonnegative and subharmonic.
As in the introduction, we set $w=u^{-2/(n-2)}$ and $P=\Delta w$.
Since $u=w^{-(n-2)/2}$, a direct computation gives
\[
 \Delta u=-\frac{n-2}{2}w^{-\frac{n}{2}}\Delta w
          +\frac{n(n-2)}{4}w^{-\frac{n+2}{2}}|\nabla w|^2 .
\]
Substituting this expression into \eqref{Original Function} and
multiplying both sides by $\frac{2}{n-2}w^{(n+2)/2}$, we obtain
the equivalent equation
\begin{equation}\label{eq:wp}
           wP=\frac{n}{2}|\nabla w|^2+\frac{2}{n-2}K .
\end{equation}
By Lemma~\ref{lem:regular}, $w\in C^{3,\alpha}_{\mathrm{loc}}(\Om)$.
Since $w>0$ and $K\in C^2(\Om)$, the right-hand side of
\eqref{eq:wp} divided by $w$ is of class $C^2$. Thus $P\in C^2(\Om)$,
and we may apply the Laplacian to \eqref{eq:wp} without assuming
that $w\in C^4(\Om)$.

Since $K\geq 0$, we deduce from \eqref{eq:wp} that $P\geq 0$
and $|\nabla w|^2\leq 2wP/n$. In particular,
\begin{equation}\label{eq:grad}
              |\nabla\sqrt w|^2\le\frac{P}{2n}.
\end{equation}

Define the operator
\[
   \cL h=u^{-2}\Div(u^2\nabla h)
        =\Delta h+2\lra{\nabla\log u,\nabla h}.
\]

Since $u^2=w^{2-n}$, the first identity below is the divergence
identity of Si and the present author \cite[Lemma~2.1]{SiWei}.
We give the computation and deduce the superharmonicity of
$u(H-P)$, which we shall use in Lemma~\ref{lem:prop}.

\Needspace{10\baselineskip}
\begin{prop}\label{prop:pressure}
The pressure satisfies
\begin{equation}\label{eq:drift}
    w\cL P=\frac{2}{n-2}\Delta K
           +n\left|\nabla^2w-\frac{P}{n}g\right|^2
           +n\Ric(\nabla w,\nabla w)\geq 0.
\end{equation}
On any open set where $P\leq H$ for some constant $H$, the
function $u(H-P)$ is nonnegative and superharmonic. More precisely,
\begin{equation}\label{eq:Z}
    \Delta\bigl(u(H-P)\bigr)=(H-P)\Delta u-u\cL P\leq 0.
\end{equation}
\end{prop}

\begin{proof}
Applying the Laplacian to \eqref{eq:wp} and using $\Delta w=P$,
we obtain
\[
    w\Delta P+2\lra{\nabla w,\nabla P}+P^2
       =\frac{n}{2}\Delta|\nabla w|^2+\frac{2}{n-2}\Delta K.
\]
By the Bochner formula,
\[
 \frac{1}{2}\Delta|\nabla w|^2
     =|\nabla^2w|^2+\lra{\nabla w,\nabla P}
                            +\Ric(\nabla w,\nabla w).
\]
Substituting the second identity into the first and collecting
the terms involving $\lra{\nabla w,\nabla P}$, we obtain
\begin{align*}
 w\Delta P-(n-2)\lra{\nabla w,\nabla P}
    &= n|\nabla^2w|^2-P^2\\
    &\quad +n\Ric(\nabla w,\nabla w)+\frac{2}{n-2}\Delta K .
\end{align*}
Since
\[
    2\nabla\log u=-(n-2)\nabla\log w,
\]
the left-hand side equals $w\cL P$. Since $\Delta w=P$, the
orthogonal decomposition of the Hessian into its trace and
trace-free parts gives
\[
    |\nabla^2w|^2
      =\left|\nabla^2w-\frac{P}{n}g\right|^2+\frac{P^2}{n}.
\]
Substituting this identity into the right-hand side gives
\eqref{eq:drift}.

For the second assertion, a direct computation gives
\begin{align*}
 \Delta\bigl(u(H-P)\bigr)
     &=(H-P)\Delta u-u\Delta P-2\lra{\nabla u,\nabla P}\\
     &=(H-P)\Delta u-u\cL P .
\end{align*}
Since $H-P\geq 0$, $\Delta u\leq 0$ and $\cL P\geq 0$, both
terms on the right-hand side are nonpositive. This proves \eqref{eq:Z}.
Note that the proof does not require division by $K$.
\end{proof}

\medskip

\section{Proof of Theorem~\ref{thm:local}}\label{sec:local}

By \eqref{eq:grad}, an upper bound for $P$ gives a gradient
estimate for $\sqrt w$. To bound $P$ in terms of $w$, we apply
this estimate near a point where $P$ is almost maximal. In
Lemma~\ref{lem:prop} we obtain a quadratic lower bound for $w$
in terms of the distance from this point.

Write $\ov{B}_s(x)=\{z:d(x,z)\leq s\}$. By the Hopf--Rinow
theorem this set is compact. Each point at
distance $s$ from $x$ can be approached from within $B_s(x)$
along a minimizing geodesic. Thus $\ov{B}_s(x)$ is the closure
of $B_s(x)$ and $\partial B_s(x)=\{z:d(x,z)=s\}$. Since $M$ is
noncompact, $\partial B_s(x)$ is nonempty for every $s>0$.

\Needspace{13\baselineskip}
\medskip

\subsection{Comparison between two concentric balls}
We first show how a positive lower bound on a small ball yields
a lower bound on a larger concentric ball. In the proof of
Lemma~\ref{lem:prop}, the common center will be the point of
first contact.

\begin{lemma}\label{lem:annulus}
Let $R>0$, $p\in M$ and $0<\delta<1$. Suppose that
\[
    U\in C(\ov{B}_{2R}(p))\cap W^{1,2}_{\mathrm{loc}}(B_{2R}(p))
\]
is nonnegative and satisfies $\Delta U\le R^{-2}U$ weakly on
$B_{2R}(p)$.
If $U\ge a>0$ on $\ov{B}_{\delta R}(p)$, then $U\ge b$ on
$\ov{B}_{3R/2}(p)$, where
\begin{equation}\label{eq:b}
             b=a\,\frac{\left(\frac{3}{2}\right)^{-n}-2^{-n}}{\delta^{-n}-2^{-n}} .
\end{equation}
In particular, $0<b<a$ and $b$ is independent of $p$ and $R$.
\end{lemma}

\begin{proof}
Set $\rho=d(p,\cdot)$. On the annulus $G=\{\delta R<\rho<2R\}$,
consider the function
\[
    B=a\,\frac{\left(\frac{R}{\rho}\right)^n-2^{-n}}
                   {\delta^{-n}-2^{-n}} .
\]
Since $\rho<2R$ and $n\geq 3$, it follows from \eqref{eq:power}
with $m=n$ that
\[
    \Delta\left(\frac{R}{\rho}\right)^n
        \geq \frac{2n}{\rho^2}\left(\frac{R}{\rho}\right)^n
        \geq \frac{1}{R^2}\left(\frac{R}{\rho}\right)^n
\]
in the sense of distributions. Subtracting $2^{-n}$ from
$(R/\rho)^n$ leaves its Laplacian unchanged and decreases
the right-hand side. Thus $\Delta B\geq R^{-2}B$ in $G$.
On the two level sets $\{\rho=\delta R\}$ and $\{\rho=2R\}$,
we have $B=a\leq U$ and $B=0\leq U$, respectively. Since
$\partial G$ is contained in their union, $B\leq U$ on $\partial G$.

By the weak comparison principle in Section~\ref{sub:comparison}
with $\tau=R^{-2}$, we have $U\geq B$ in $G$. This argument
requires no regularity of the distance spheres. Since $B$ is
decreasing in $\rho$ and takes the value $b$ at $\rho=3R/2$,
we have $U\geq b$ for $\delta R<\rho\leq 3R/2$. On the smaller
closed ball, $U\geq a>b$ by assumption.
\end{proof}

We shall apply Lemma~\ref{lem:annulus} with $d(x,p)=R$. In this case,
\[
    \ov{B}_{\frac{R}{2}}(x)\subset\ov{B}_{\frac{3R}{2}}(p)
      \subset\ov{B}_{2R}(p)\subset B_{4R}(x).
\]
Thus a lower bound near $p$ gives a lower bound on
$\ov{B}_{R/2}(x)$.
\medskip

\subsection{Quadratic growth near a point of almost maximal pressure}
\label{sub:prop}
We shall apply the following lemma twice, first on a ball to
prove Theorem~\ref{thm:local} and then on $M$ to prove
Theorem~\ref{thm:main}. The proof is motivated by the first
contact argument of He, Sun, and Wang \cite[Proposition~5.2]{HSWcritical}.
Here we impose a condition directly on the pressure $P$. For
a variable potential, the superharmonicity of $u(H-P)$ in
Proposition~\ref{prop:pressure} will play a crucial role.
We use the convention $B_\infty(x)=M$.

\begin{lemma}\label{lem:prop}
There is a constant $N\ge\sqrt{8n}$ depending only on $n$ for
which the following assertion holds with $\eps=N^{-2n}$.
Let $0<T\le\infty$ and suppose $u$ is a positive weak solution
of \eqref{Original Function} on $B_T(x)$, with $K\in C^2(B_T(x))$,
$K\ge0$ and $\Delta K\ge0$ there. Suppose further that $P(x)>0$ and that
\begin{equation}\label{eq:near}
                    \sup_{B_T(x)} P\le(1+\eps)P(x).
\end{equation}
Then
\begin{equation}\label{eq:growth}
    w(y)\ge\frac{P(x)}{8n}\,d(x,y)^2
    \quad\text{for}\quad
    N\sqrt{\frac{w(x)}{P(x)}}\le d(x,y)<\frac{T}{4}.
\end{equation}
\end{lemma}

\begin{proof}
We argue by contradiction. If \eqref{eq:growth} fails, let $R$
be the first radius in the stated range at which $w$ touches
or falls below the quadratic function in \eqref{eq:growth}
(see Step~3). We shall compare the upper and lower bounds for
$w$ on the smaller sphere $\partial B_{R/N}(x)$.

The inequality $R/N<R$ alone does not allow us to use the
minimality of $R$ on this sphere. We must also check that $R/N$
is at least the lower endpoint in \eqref{eq:growth}. In Step~6
we obtain an upper bound for $w$ at points of $\ov{B}_{R/N}(x)$
where $P\geq P(x)$, without using the minimality of $R$. In
Step~7 we use this bound first at the center to locate $R/N$
in the required interval and then at a point on the sphere
to obtain a contradiction.

\medskip
\proofstep{1}{Choice of the constants}
Take $a=1/(8n)$ and $\delta=\sqrt a/4$. Thus $0<\delta<1/8$.
Let $b$ be the number in \eqref{eq:b} for this choice of $a$
and $\delta$. It is positive and depends only on $n$.

Choose $N\ge a^{-1/2}=\sqrt{8n}$ so large that
\begin{equation}\label{eq:N}
                    \frac{2}{N^2}+\frac{8}{N}+\frac{5^{n-2}}{N^4}<b .
\end{equation}
Such an $N$ exists since $b>0$ is fixed and the left-hand side
tends to zero as $N\to\infty$. Fix this $N$, which depends only
on $n$, and set $\eps=N^{-2n}$. Then $N>2$ and $0<\eps<1$.
In Step~6 the first two terms in \eqref{eq:N} come from the
quadratic upper bound and the last from the superharmonic
term in $U$.

\proofstep{2}{Normalization and an upper bound for $w$}
With $x$ fixed, put $\widetilde u=P(x)^{(n-2)/2}u$. Since
$P(x)$ is a positive constant in this rescaling, we have
\[
    -\Delta\widetilde u
       =P(x)^{\frac{n-2}{2}}K u^{\frac{n+2}{n-2}}
       =\frac{K}{P(x)^2}\,\widetilde u^{\frac{n+2}{n-2}} .
\]
The new potential $K/P(x)^2$ is still nonnegative and
subharmonic. Moreover,
\[
    \widetilde w=\widetilde u^{-\frac{2}{n-2}}=\frac{w}{P(x)},
    \qquad \widetilde P=\Delta\widetilde w=\frac{P}{P(x)}.
\]
In particular, the lower endpoint in \eqref{eq:growth} is unchanged, since
\[
    \widetilde P(x)=1,\qquad
    \sup_{B_T(x)}\widetilde P\leq 1+\eps,\qquad
    N\sqrt{\widetilde w(x)}=N\sqrt{\frac{w(x)}{P(x)}}.
\]

In the rest of the proof we omit the tildes. Set
\[
    h=\sqrt{w(x)},\qquad r(z)=d(x,z),\qquad H=1+\eps.
\]
It suffices to show that $w\geq ar^2$ for $Nh\leq r<T/4$.
We may assume $Nh<T/4$, since otherwise there is nothing
to prove.

Set $L=\sqrt{H/(2n)}$. Since $1<H<2$, we have
$4a\leq L^2\leq 1$. By \eqref{eq:grad}, $|\nabla\sqrt w|\leq L$
in $B_T(x)$. For $z\in B_T(x)$, a minimizing geodesic from $x$
to $z$ lies in $B_T(x)$. Integrating along this geodesic gives
\begin{equation}\label{eq:lip}
                       \sqrt{w(z)}\le h+Lr(z).
\end{equation}

\proofstep{3}{The first radius of contact}
Suppose that $w(y)<a r(y)^2$ for some $y$ with $Nh\leq r(y)<T/4$.
The set
\[
    \bigl\{z\in\ov{B}_{r(y)}(x): r(z)\geq Nh,\ w(z)\leq a r(z)^2\bigr\}
\]
contains $y$ and is closed in the compact ball
$\ov{B}_{r(y)}(x)\subset B_T(x)$. Choose a point $p$ in this
set nearest to $x$ and put $R=r(p)$. Then
\[
    Nh\leq R\leq r(y)<\frac{T}{4},\qquad w(p)\leq aR^2.
\]
By the choice of $R$, we have
\begin{equation}\label{eq:before}
               w(z)>a r(z)^2\qquad\text{if }Nh\le r(z)<R .
\end{equation}

\Needspace{5\baselineskip}
We may have $R=Nh$. In this case the interval in
\eqref{eq:before} is empty and $w(p)$ may be strictly less than
$aR^2$. In Steps~4--6 we use only that $p$ and $R$ satisfy
$d(x,p)=R$, $Nh\leq R<T/4$ and $w(p)\leq aR^2$.
We do not use \eqref{eq:before} until Step~7.

\proofstep{4}{Construction of the auxiliary function $U$}
We shall apply Lemma~\ref{lem:annulus} with center $p$ to
obtain a lower bound near $x$. Since $4R<T$, we work in
$B_{4R}(x)\Subset B_T(x)$. We need a nonnegative function $U$
satisfying $\Delta U\leq R^{-2}U$ in this ball and having a
positive lower bound on $\ov{B}_{\delta R}(p)$ independent of $R$.

Squaring \eqref{eq:lip}, we obtain
\[
    (h+Lr)^2-w=h^2+2hLr+L^2r^2-w\geq 0.
\]
This difference vanishes at $x$. At $p$, however, we have
$w(p)\leq aR^2$ and $L^2\geq 4a$, so that
\[
    (h+LR)^2-w(p)\geq (L^2-a)R^2\geq 3aR^2.
\]
The difficulty lies in estimating the Laplacian of the linear
term $2hLr$. Indeed, by \eqref{eq:distweak} and
Lemma~\ref{lem:distance}, we have, in the sense of distributions
away from $x$,
\[
    \Delta\bigl((h+Lr)^2-w\bigr)
       \leq H-P+\frac{2hL(n-1)}{r}.
\]
The last term is unbounded near $x$. We therefore replace $2hLr$
by its upper bound $8hLR$ on $B_{4R}(x)$ and set
\begin{equation}\label{eq:D}
    D_R=h^2+8hLR+L^2r^2-w\geq 0.
\end{equation}
Up to a constant factor, this is the comparison function in
\cite[Step~4 of the proof of Proposition~5.2]{HSWcritical} for
the ordinary Laplacian with comparison radius $4R$. This
replacement increases the upper bound for $w$ by at most
$8R^2/N$. Indeed, $h/R\leq 1/N$ and $L\leq 1$ give
\[
    0\leq \frac{8hLR-2hLr}{R^2}\leq\frac{8Lh}{R}\leq\frac{8}{N}.
\]
Since $8hLR$ is constant, Lemma~\ref{lem:distance} and
$2nL^2=H$ give
\begin{equation}\label{eq:diff}
            \Delta D_R\le 2nL^2-P=H-P
                   \quad\text{in }B_{4R}(x).
\end{equation}

By \eqref{eq:diff}, if $H-P\leq D_R/R^2$, then $D_R/R^2$
would satisfy the differential inequality in Lemma~\ref{lem:annulus}.
Even at $x$ we cannot deduce this bound. Indeed,
\[
    H-P(x)=\eps,\qquad \frac{D_R(x)}{R^2}=\frac{8Lh}{R},
\]
and $Nh\leq R$ gives only an upper bound for $h/R$.
We therefore add to $D_R/R^2$ a superharmonic function which
dominates $H-P$. The sum is then at least $H-P$, while its
Laplacian is still bounded above by $(H-P)/R^2$.

Adding the constant $H$ would suffice for this purpose, but a
lower bound for the sum would then give no information on $w$.
By \eqref{eq:Z}, $u(H-P)$ is superharmonic. The advantage of
adding a multiple of this function is seen near $x$, where
$D_R/R^2$ is small for large $N$. A uniform positive lower bound
for the sum then gives one for the added term. Since
$0\leq H-P\leq\eps$ wherever $P\geq 1$, we obtain a lower bound
for $u$ at such points and hence an upper bound for $w$.
We shall make this argument precise in Step~6.

To determine the multiple, we estimate $1/u$ on $B_{4R}(x)$.
By \eqref{eq:lip} and $Nh\leq R$, we have
\[
    \sqrt w\leq h+4LR\leq (N^{-1}+4)R\leq 5R
    \quad\text{in } B_{4R}(x).
\]
Since $1/u=(\sqrt w)^{n-2}$, it follows that
\begin{equation}\label{eq:error}
    0\leq H-P\leq (5R)^{n-2}u(H-P).
\end{equation}
We therefore set
\begin{equation}\label{eq:U}
    U=\frac{D_R}{R^2}+(5R)^{n-2}u(H-P).
\end{equation}
Both terms are nonnegative. By \eqref{eq:Z}, \eqref{eq:diff}
and \eqref{eq:error}, we have
\begin{align*}
    \Delta U
       &=\frac{\Delta D_R}{R^2}+(5R)^{n-2}\Delta\bigl(u(H-P)\bigr)\\
       &\leq\frac{H-P}{R^2}
        \leq\frac{(5R)^{n-2}u(H-P)}{R^2}
        \leq\frac{U}{R^2}
\end{align*}
in the sense of distributions on $B_{4R}(x)$. Since $u,w,P$
are of class $C^2$ and $r^2$ is locally Lipschitz, $U$ is locally
Lipschitz as well. Thus $U$ has the regularity required in
Lemma~\ref{lem:annulus} even on the cut locus of $x$.

\proofstep{5}{A lower bound for $U$ near $x$}
We first show that $U\geq a$ on $\ov{B}_{\delta R}(p)$. For
any $z\in\ov{B}_{\delta R}(p)$, the triangle inequality gives
\[
                  r(z)\ge R-d(p,z)\ge(1-\delta)R\ge\frac{7R}{8} .
\]
Every point on a minimizing geodesic from $p$ to $z$ has distance
at most $(1+\delta)R$ from $x$. Hence the whole geodesic lies in
$B_{4R}(x)$, where $|\nabla\sqrt w|\le L$. Integrating along it
and using $w(p)\leq aR^2$, $L\leq 1$ and $\delta=\sqrt a/4$, we obtain
\[
        \sqrt{w(z)}\le\sqrt{w(p)}+L\,d(p,z)
                    \le(\sqrt a+\delta)R=\frac{5}{4}\sqrt a\,R .
\]
Using these two estimates in \eqref{eq:D} and \eqref{eq:U},
together with $L^2\geq 4a$, we obtain
\begin{align*}
           U(z)&\ge\frac{D_R(z)}{R^2}\\
               &\ge L^2\left(\frac{r(z)}{R}\right)^2
                         -\frac{w(z)}{R^2}\\
               &\ge 4a\left(\frac{7}{8}\right)^2
                       -\frac{25}{16}a
                 =\frac{3}{2}a .
\end{align*}

Since $\ov{B}_{2R}(p)\subset B_{4R}(x)$, Lemma~\ref{lem:annulus}
gives $U\geq b$ on $\ov{B}_{3R/2}(p)$. As $d(x,p)=R$, the
triangle inequality gives $\ov{B}_{R/2}(x)\subset\ov{B}_{3R/2}(p)$.
Consequently,
\begin{equation}\label{eq:reach}
                   U\ge b \quad\text{on }\ov{B}_{\frac{R}{2}}(x).
\end{equation}
Here $b$ is the constant fixed in Step~1, independent of $R$.

\proofstep{6}{An upper bound for $w$ at points where $P\geq 1$}
We claim that, for any $z\in\ov{B}_{R/N}(x)$,
\begin{equation}\label{eq:implication}
                P(z)\ge1\quad\Longrightarrow\quad
                   \sqrt{w(z)}<\frac{R}{N^2}.
\end{equation}
We choose the upper bound in \eqref{eq:implication} so that
at $z=x$ it gives $Nh<R/N$. This will allow us to apply
\eqref{eq:before} on the smaller sphere.

Fix $z\in\ov{B}_{R/N}(x)$ with $P(z)\geq 1$. Since $N>2$,
\eqref{eq:reach} gives $U(z)\geq b$. For the first term in
\eqref{eq:U}, we use $h\leq R/N$, $r(z)\leq R/N$ and $L\leq 1$
in \eqref{eq:D} to obtain
\begin{align*}
          \frac{D_R(z)}{R^2}
              &\le \left(\frac{h}{R}\right)^2
                     +8L\frac{h}{R}
                     +L^2\left(\frac{r(z)}{R}\right)^2\\
              &\le \frac{2}{N^2}+\frac{8}{N} .
\end{align*}
For the second term, we have $1\leq P(z)\leq H=1+\eps$ and
hence $0\leq H-P(z)\leq\eps$. If $\sqrt{w(z)}\geq R/N^2$,
then, since $u=(\sqrt w)^{-(n-2)}$ and $\eps=N^{-2n}$, we would
have
\begin{align*}
    (5R)^{n-2}u(z)\bigl(H-P(z)\bigr)
        &=\left(\frac{5R}{\sqrt{w(z)}}\right)^{n-2}
            \bigl(H-P(z)\bigr)\\
        &\leq (5N^2)^{n-2}N^{-2n}
         =\frac{5^{n-2}}{N^4}.
\end{align*}
The two estimates and \eqref{eq:N} would then give
\[
    b\leq U(z)
       \leq\frac{2}{N^2}+\frac{8}{N}+\frac{5^{n-2}}{N^4}<b,
\]
a contradiction. This proves \eqref{eq:implication} on the
closed ball, including its boundary. We have not used
\eqref{eq:before}.

\Needspace{12\baselineskip}
\proofstep{7}{Comparison on the smaller sphere}
We first apply \eqref{eq:implication} at the center $x$.
Since $P(x)=1$, we obtain $h=\sqrt{w(x)}<R/N^2$. Hence
\begin{equation}\label{eq:range}
                         Nh<\frac{R}{N}<R .
\end{equation}
This rules out $R=Nh$, the case left open in Step~3. We can
now use the minimality of $R$. By \eqref{eq:before} and
\eqref{eq:range}, every point $z$ on $\partial B_{R/N}(x)$
satisfies
\[
    \sqrt{w(z)}>\sqrt a\,\frac{R}{N}\geq\frac{R}{N^2},
\]
where we have used $N\geq a^{-1/2}$. It remains to find a point
on this sphere where \eqref{eq:implication} applies.

By compactness, $P$ attains its maximum on $\ov{B}_{R/N}(x)$.
By \eqref{eq:drift}, $\cL P\geq 0$ in $B_{R/N}(x)$, and the
drift $2\nabla\log u$ is bounded on the closed ball since $u$ is
positive and $C^1$ there. If the maximum is attained in the
interior, the strong maximum principle \cite{GT} implies that
$P$ is constant on $B_{R/N}(x)$, which is connected by minimizing
geodesics issuing from $x$. By continuity the maximum is then
attained on the boundary as well.

Thus there is a point $z\in\partial B_{R/N}(x)$ such that
\[
    P(z)=\max_{\partial B_{\frac{R}{N}}(x)}P\geq P(x)=1.
\]
Since \eqref{eq:implication} holds on the closed ball, we can
apply it a second time, now at $z$. We obtain
\[
    \sqrt{w(z)}<\frac{R}{N^2},
\]
contradicting the lower bound on the sphere.

Thus $\widetilde w(y)\geq a\,d(x,y)^2$ in the required range.
Recalling that $\widetilde w=w/P(x)$ and $a=1/(8n)$, we obtain
\eqref{eq:growth}.
\end{proof}

\begin{remark} \label{rem:endpoint}

Some lower bound on the radius in \eqref{eq:growth} is necessary
even in Euclidean space. Indeed, let $w(z)=a+b|z|^2$ on
$\R^n$, where $a,b>0$. By \eqref{eq:wp}, $K=n(n-2)ab$ and
$P=2nb$. Thus \eqref{eq:near} holds for every $x$ with $T=\infty$.

Choose $|x|>2\sqrt{a/b}$. Applying \eqref{eq:growth} at $y=0$
without a restriction on the radius would give $a\ge b|x|^2/4$,
a contradiction. The lower endpoint in the lemma satisfies
\[
       N\sqrt{\frac{w(x)}{P(x)}}
         \ge \sqrt{8n}\sqrt{\frac{a+b|x|^2}{2nb}}\ge 2|x|.
\]
For $|y-x|\ge2|x|$ we have $|y|\ge |y-x|/2$, so
$w(y)\ge b|y-x|^2/4$ as claimed.
\end{remark}

\medskip

\begin{proof}[Proof of Theorem~\ref{thm:local}]
We adapt the point selection argument of He, Sun, and Wang
\cite[proof of Proposition~6.1]{HSWcritical}. We apply it to the
pressure $P$ to find a ball on which \eqref{eq:near} holds.
We may assume that $\sup_{B_{2D}(z)}w<\infty$, since otherwise
\eqref{eq:local} is immediate. Consider
\[
          \Phi(\xi)=\left(\frac{3D}{2}-d(z,\xi)\right)^2P(\xi)
                        \quad\text{on }\ov{B}_{\frac{3D}{2}}(z).
\]
Since $\ov{B}_{3D/2}(z)$ is compact and contained in $B_{2D}(z)$,
the function $\Phi$ attains its maximum. Moreover,
\[
    \frac{3D}{2}-d(z,\xi)\geq \frac{D}{2}\quad \text{for} \quad \xi\in B_D(z).
\]
Hence
\begin{equation}\label{eq:phi}
           \frac{D^2}{4}\sup_{B_D(z)}P\le\max\Phi .
\end{equation}
If $\max\Phi=0$, the conclusion follows from \eqref{eq:phi}.
Otherwise, let $x$ be a maximum point of $\Phi$ and set
$t=3D/2-d(z,x)$. Since $\Phi$ vanishes on $\partial B_{3D/2}(z)$,
we have $t>0$ and $P(x)>0$.

Let $N$ and $\eps$ be as in Lemma~\ref{lem:prop}. Choose
$0<\gamma<1$, depending only on $n$, such that
\[
    (1-\gamma)^{-2}\le1+\eps.
\]
For any $\xi\in B_{\gamma t}(x)$, the triangle inequality gives
\[
        \frac{3D}{2}-d(z,\xi)\ge t-d(x,\xi)>(1-\gamma)t .
\]
In particular, $B_{\gamma t}(x)\subset B_{3D/2}(z)$.
Comparing the values of $\Phi$ at $\xi$ and $x$, we obtain
\[
                (1-\gamma)^2t^2P(\xi)\le\Phi(\xi)\le t^2P(x).
\]
Dividing by $(1-\gamma)^2t^2$ and using the choice of $\gamma$,
we see that \eqref{eq:near} holds with $T=\gamma t$.

We compare $\gamma t/8$ with the lower endpoint in
\eqref{eq:growth}. If $\gamma t/8<N\sqrt{w(x)/P(x)}$, then
\[
    t^2P(x)<64\gamma^{-2}N^2w(x).
\]
If $\gamma t/8\geq N\sqrt{w(x)/P(x)}$, choose a point
$y\in\partial B_{\gamma t/8}(x)$. Since
\[
    N\sqrt{\frac{w(x)}{P(x)}}\leq d(x,y)<\frac{\gamma t}{4},
\]
we can apply Lemma~\ref{lem:prop} with $T=\gamma t$ to obtain
\[
    w(y)\geq\frac{P(x)}{8n}\left(\frac{\gamma t}{8}\right)^2.
\]
Here $y\in B_{\gamma t}(x)\subset B_{2D}(z)$. Since $N^2\geq 8n$,
in either case we have
\[
    \max\Phi=t^2P(x)\leq 64\gamma^{-2}N^2\sup_{B_{2D}(z)}w.
\]

Combining this estimate with \eqref{eq:phi} yields
\eqref{eq:local} with $C_n=256\gamma^{-2}N^2$. Multiplying
\eqref{eq:local} by $\sup_{B_{2D}(z)}w$ and using \eqref{eq:wp},
we obtain \eqref{eq:localf}.
\end{proof}

\medskip

\section{Proof of Theorem~\ref{thm:main}}\label{sec:rigid}

Let $u$ be a positive weak solution of \eqref{Original Function}
on $M$ under the assumptions of Theorem~\ref{thm:main}. We first
use Theorem~\ref{thm:local} to bound $P$ on $M$ and then apply
Lemma~\ref{lem:prop} to obtain the decay of $u$ at infinity.
With these two estimates we show that $P$ is constant.

\medskip

\subsection{Decay of $u$ and constancy of the pressure}

\begin{prop}\label{prop:rigid}
There are constants $\lambda>0$ and $K_0>0$ such that
$P\equiv n\lambda$, $K\equiv K_0$ and
\begin{equation}\label{eq:hessian}
                           \nabla^2w=\lambda g .
\end{equation}
\end{prop}

\begin{proof}
Fix $o\in M$. By \eqref{eq:upper}, we have
$\sup_{B_{2D}(o)}w\leq C(1+2D)^2$ for any $D>0$, where $C$ is
independent of $D$. Applying Theorem~\ref{thm:local}, we obtain
\[
         \sup_{B_D(o)}P\le C_n C\,\frac{(1+2D)^2}{D^2}
                         \le 9C_n C \qquad(D\ge1).
\]
Since $K\geq 0$ and $K\not\equiv 0$, it follows from
\eqref{eq:wp} that $P$ is positive somewhere. Letting
$D\to\infty$ in the above estimate, we obtain
\[
    0<\sup_M P<\infty.
\]

Let $N$ and $\eps$ be as in Lemma~\ref{lem:prop}. Choose
$x\in M$ such that $(1+\eps)P(x)>\sup_M P$. Then \eqref{eq:near}
holds with $T=\infty$, even if $P$ does not attain its supremum.
Fix this $x$ and write $r=d(x,\cdot)$. By Lemma~\ref{lem:prop},
\[
    w\geq \frac{P(x)}{8n}\,r^2
    \quad\text{for } r\geq N\sqrt{\frac{w(x)}{P(x)}}.
\]
Since $u=w^{-(n-2)/2}$, we obtain, for the same range of $r$,
\begin{equation}\label{eq:decay}
    u\leq \left(\frac{8n}{P(x)}\right)^{\frac{n-2}{2}}r^{2-n}.
\end{equation}
Combining this with \eqref{eq:upper} centered at $x$, we obtain
\[
    c\,r^{2-n}\leq u\leq C r^{2-n}
    \quad\text{outside a compact set}.
\]
Only the upper bound is needed below.

\Needspace{9\baselineskip}
We next show that $P$ is constant. By \eqref{eq:drift}, we have
\[
    \Div(u^2\nabla P)=u^2\cL P\ge0.
\]
Let $\eta$ be a compactly supported Lipschitz function with
$0\leq\eta\leq 1$. Since $P\geq 0$, we may use $\eta^2P$ as a
nonnegative test function by approximation. Integrating by
parts, we obtain
\[
 \int_M\eta^2u^2|\nabla P|^2\,d\mu
       \le -2\int_M\eta Pu^2\lra{\nabla\eta,\nabla P}\,d\mu .
\]
By Young's inequality, the right-hand side is bounded above by
\[
    \frac{1}{2}\int_M\eta^2u^2|\nabla P|^2\,d\mu
    +2\int_M P^2u^2|\nabla\eta|^2\,d\mu .
\]
Absorbing the first integral into the left-hand side and using
$0\leq P\leq\sup_M P$, we obtain
\begin{equation}\label{eq:caccioppoli}
       \int_M\eta^2u^2|\nabla P|^2\,d\mu
             \le 4\left(\sup_M P\right)^2\int_M u^2|\nabla\eta|^2\,d\mu .
\end{equation}

Take $R$ so large that \eqref{eq:decay} holds outside $B_R(x)$
and set
\[
    \eta=
    \begin{cases}
        1 & \text{on } B_R(x),\\
        2-\displaystyle\frac{r}{R} & \text{on } B_{2R}(x)\setminus B_R(x),\\
        0 & \text{outside } B_{2R}(x).
    \end{cases}
\]
Then $|\nabla\eta|\leq R^{-1}$ almost everywhere. By
\eqref{eq:decay}, we have $u^2\leq C R^{4-2n}$ on the support
of $\nabla\eta$. By the Bishop--Gromov volume comparison theorem
\cite{Pet}, $\mu(B_{2R}(x))\leq C_n R^n$. Using these estimates
in \eqref{eq:caccioppoli}, we obtain
\begin{align*}
       \int_{B_R(x)}u^2|\nabla P|^2\,d\mu
        &\le C R^{-2}R^{4-2n}\mu(B_{2R}(x))\\
        &\le C R^{2-n}.
\end{align*}
Fix $s>0$. For all sufficiently large $R>s$, the same bound
holds for the integral over $B_s(x)$. Since $n\geq 3$, letting
$R\to\infty$ gives
\[
    \int_{B_s(x)}u^2|\nabla P|^2\,d\mu=0.
\]
Thus $\nabla P=0$ on $B_s(x)$ by the positivity of $u$ and
the continuity of $\nabla P$. Since $s$ is arbitrary and $M$
is connected, $P\equiv\sup_M P=n\lambda$ for some $\lambda>0$.

Since $P\equiv n\lambda$, the left-hand side of \eqref{eq:drift}
vanishes. Each term on the right is nonnegative. Hence
\[
    \nabla^2w=\lambda g,\qquad
    \Ric(\nabla w,\nabla w)=0,\qquad
    \Delta K=0.
\]
Finally, differentiating \eqref{eq:wp} along an arbitrary
vector field $Y$ and using \eqref{eq:hessian}, we obtain
\begin{align*}
    \frac{2}{n-2}\,Y(K)
      &=n\lambda\,Y(w)-n\nabla^2w(Y,\nabla w)\\
      &=n\lambda\,Y(w)-n\lambda\,g(Y,\nabla w)=0 .
\end{align*}
Thus $dK=0$ and $K$ is constant on $M$. Its value $K_0$ is
positive because $K\ge0$ and $K\not\equiv0$.
\end{proof}

\medskip

\begin{proof}[Proof of Theorem~\ref{thm:main}]
By Proposition~\ref{prop:rigid}, $K\equiv K_0>0$ and
$\nabla^2w=\lambda g$ for some $\lambda>0$. Since
$\Delta w=n\lambda>0$, $w$ is nonconstant. It is smooth by
interior elliptic regularity.

Since $\nabla^2w=(\Delta w/n)g$ and
$\Ric(\nabla w,\nabla w)=0$ by \eqref{eq:drift}, we may apply
\cite[Lemma~2.10]{Catino} to $w$. In the splitting case, $w$
would be an affine function of the $\R$-variable alone, contrary
to $\Delta w=n\lambda>0$. Thus $(M^n,g)$ is isometric to
$(\R^n,g_{\mathrm{eucl}})$ and, under this isometry,
\[
                        w(x)=a+b|x-x_0|^2 .
\]
Here $a=w(x_0)>0$, and comparing $\Delta w=2nb$ with $n\lambda$
gives $b=\lambda/2>0$.

The gradient of $w$ vanishes at $x_0$. Evaluating
\eqref{eq:wp} there gives
\[
    2nab=\frac{2K_0}{n-2},\qquad\text{or equivalently,}\qquad
    K_0=n(n-2)ab.
\]
Since $u=w^{-(n-2)/2}$, this gives the expression for $u$ in
Theorem~\ref{thm:main}. The unique minimum point $x_0$ of $w$
is the unique maximum point of $u$.
\end{proof}

\Needspace{12\baselineskip}
As a consequence of Theorem~\ref{thm:main}, every nonnegative
weak solution has finite energy in the sense of \eqref{finite energy}.

\begin{cor}\label{cor:energy}
Let $M$ and $K$ be as in Theorem~\ref{thm:main}. Then every
nonnegative weak solution of \eqref{Original Function} is either
identically zero or of the form given in Theorem~\ref{thm:main}
with $K\equiv n(n-2)ab$. In the latter case,
\begin{equation}\label{eq:energy}
      0<\int_M|\nabla u|^2\,d\mu
             =\int_M K u^{\frac{2n}{n-2}}\,d\mu<\infty .
\end{equation}
In particular, if $K$ is nonconstant or $M$ is not isometric to
$\R^n$, the zero solution is the only nonnegative weak solution.
\end{cor}

\begin{proof}
Suppose that $u$ is nonnegative and not identically zero.
The proof of Lemma~\ref{lem:regular} gives a nonnegative
$C^2$ representative before any use is made of strict positivity.
The strong minimum principle now gives $u>0$ on $M$, and
Theorem~\ref{thm:main} applies.

In Euclidean coordinates, set $r=|x-x_0|$. Differentiating
$u=(a+br^2)^{-(n-2)/2}$, we obtain
\[
             |\nabla u|=(n-2)br(a+br^2)^{-\frac{n}{2}}.
\]
In particular, as $r\to\infty$,
\[
    u=O(r^{2-n}),\qquad |\nabla u|=O(r^{1-n}).
\]

In polar coordinates the radial integrands for the Dirichlet
energy and the integral of $K_0u^{2n/(n-2)}$ are bounded by
$Cr^{1-n}$ and $Cr^{-n-1}$, respectively, for $r\geq 1$.
Both integrals converge at infinity since $n\geq 3$, and
$u$ is smooth near $x_0$.

Multiplying \eqref{Original Function} by $u$ and integrating
by parts, we obtain
\[
    \int_{B_R(x_0)}|\nabla u|^2\,d\mu
       -\int_{B_R(x_0)} K_0 u^{\frac{2n}{n-2}}\,d\mu
        =\int_{\partial B_R(x_0)}u\,\partial_\nu u\,dS ,
\]
where $\nu$ denotes the outward unit normal. For $R$ sufficiently
large, $|u\,\partial_\nu u|\leq C R^{3-2n}$ on $\partial B_R(x_0)$.
It follows that
\[
    \left|\int_{\partial B_R(x_0)}u\,\partial_\nu u\,dS\right|
        \leq C R^{3-2n}R^{n-1}=C R^{2-n}.
\]
Letting $R\to\infty$, we obtain
\eqref{eq:energy}, where the strict inequality follows from
$K_0>0$ and $u>0$.
\end{proof}

\medskip

\subsection*{Origins of this work}
The author has been interested in this problem for years.
Jixiang Si studied this problem in his master's thesis under
my supervision. His work led to our joint paper \cite{SiWei}.
I am grateful to Professor Youde Wang for sending me his joint
manuscript with Jie He and Linlin Sun \cite{HSWcritical}.
It occurred to me then that, for a nonnegative subharmonic
potential $K\not\equiv0$, the rigidity results of Catino and
Monticelli might hold without any assumption on the energy
of $u$ or on the behavior of $u$ and $K$ at infinity.

\medskip

\subsection*{Use of generative AI}
The author used ChatGPT to gain a better
understanding of the proof in \cite{HSWcritical}. ChatGPT was also used to assist in developing and verifying parts of
the proof of Lemma~\ref{lem:prop} and in revising the manuscript.
The author has carefully checked all the arguments and takes
sole responsibility for the contents of this paper.


\end{document}